\documentclass[reqno]{amsart}
\usepackage{amsmath,amssymb}
\usepackage[T1]{fontenc}
\usepackage{lmodern}
\usepackage{microtype}
\usepackage[hidelinks,hypertexnames=false,bookmarksnumbered]{hyperref}

\hypersetup{%
    pdftitle={Fitting height and divisibility between character degrees and codegrees},
    pdfsubject={Character theory of finite groups},
    pdfkeywords={Fitting height, character degree, codegree, solvable linear group}
}
\allowdisplaybreaks[1]
\numberwithin{equation}{section}
\newtheorem{mainthm}{Theorem}

\newtheorem{theorem}{Theorem}[section]
\newtheorem{lemma}[theorem]{Lemma}
\newtheorem{proposition}[theorem]{Proposition}
\DeclareMathOperator{\Irr}{Irr}
\DeclareMathOperator{\cd}{cd}
\DeclareMathOperator{\cod}{cod}
\DeclareMathOperator{\Ind}{Ind}
\DeclareMathOperator{\Aut}{Aut}
\DeclareMathOperator{\Sp}{Sp}
\DeclareMathOperator{\GL}{GL}
\DeclareMathOperator{\PGL}{PGL}
\DeclareMathOperator{\PGammaL}{P\Gamma L}
\DeclareMathOperator{\End}{End}
\DeclareMathOperator{\Gal}{Gal}
\newcommand{\F}{\mathbb F}
\newcommand{\cdN}{\cd_N}
\newcommand{\IrrN}{\Irr_N}

\title[Fitting height and character degrees]{Fitting height and divisibility between character degrees and codegrees}
\author{Kunyu Chen}
\date{}

\DeclareMicrotypeSet{maintext}{encoding=T1,size=10}
\UseMicrotypeSet[expansion]{maintext}
\begin{document}
\begin{abstract}
    Let $G$ be a finite solvable group of Fitting height $t$.
    We prove that at least $t-1$ distinct degrees occur among the irreducible complex characters of $G$ whose degrees do not divide their codegrees.
    The bound is sharp.
    For $t>0$ we construct a chain of $t$ characters with strictly decreasing kernels and strictly increasing degrees and codegrees.
    Their kernel quotients have heights $1,\ldots,t$, and all but the first character satisfy the nondivisibility condition.
    Our main tool is an orbit theorem for a nontrivial solvable group $H$ acting faithfully and irreducibly on a nonzero finite space over the prime field $\F_p$.
    We find an orbit of length $m$ and a prime $q\ne p$ for which the $q$-part of $m^2$ exceeds that of $|H|$.
    We also obtain the corresponding bound for generalized Fitting height when the group induced on each abelian chief factor is solvable.
\end{abstract}
\maketitle

\section{Introduction}\label{sec:introduction}

All groups in this paper are finite.
Write $\Irr(G)$ for the set of irreducible complex characters of $G$.
The \emph{codegree} of $\chi\in\Irr(G)$ is
\begin{equation*}
    \cod_G(\chi)=\frac{|G:\ker\chi|}{\chi(1)}.
\end{equation*}
This is an integer: $\chi$ factors through an irreducible character of $G/\ker\chi$, whose degree divides the order of that quotient.
Following Lv, Deng and Yang~\cite{Lv2025}, put
\begin{align*}
    \IrrN(G)&=\{\chi\in\Irr(G)\mid \chi(1)\nmid\cod_G(\chi)\},\\
    \cdN(G)&=\{\chi(1)\mid\chi\in\IrrN(G)\}.
\end{align*}
Thus we count distinct degrees, and the condition on a character is
\begin{equation*}
    \chi(1)^2\nmid |G:\ker\chi|.
\end{equation*}
The kernel matters even for small groups.
The character of degree two of $S_4$ inflated from $S_3$ belongs to $\IrrN(S_4)$, since $4\nmid 6$, although $4\mid |S_4|$.

Let $h(G)$ be the least length of a $G$-normal series with nilpotent factors for a solvable group $G$, with $h(1)=0$.
Lv, Deng and Yang~\cite[Theorems~1.1 and~1.3]{Lv2025} proved that $|\cdN(G)|=1$ implies that $G$ is solvable of Fitting height two, and established the following inequality for solvable groups of odd order.
They suggested that it should hold also in even order.

\begin{mainthm}\label{thm:height}
    Let $G$ be a solvable group of Fitting height $h(G)$.
    Then
    \begin{equation*}
        h(G)\le |\cdN(G)|+1.
    \end{equation*}
\end{mainthm}

The odd-order proof of Lv, Deng and Yang already uses characters with prescribed kernel quotient heights and distinct degrees.
Chen and Lv~\cite[p.~3496]{chenFiniteGroupsFew2025} conjectured that for a solvable group of even order every height $i$ with $2\le i\le h(G)$ is realized by $G/\ker\chi$ for some $\chi\in\IrrN(G)$.
Our next result gives these characters in a single chain and orders both their degrees and their codegrees.

\begin{mainthm}\label{thm:chain}
    Let $G\ne1$ be solvable and let $t=h(G)$.
    There are $\chi_1,\ldots,\chi_t\in\Irr(G)$ such that $\chi_1$ is nonprincipal and linear, $\chi_i\in\IrrN(G)$ for $2\le i\le t$, and $h(G/\ker\chi_i)=i$ for $1\le i\le t$.
    Moreover,
    \begin{align*}
        \ker\chi_1&>\ker\chi_2>\cdots>\ker\chi_t,\\
        1=\chi_1(1)&<\chi_2(1)<\cdots<\chi_t(1),\\
        \cod_G(\chi_1)&<\cod_G(\chi_2)<\cdots<\cod_G(\chi_t).
    \end{align*}
\end{mainthm}

There are precedents for the three strict inequalities in a single step.
For example, let $\chi\in\Irr(G)$ have nonnilpotent kernel.
Broline and Garrison's theorem~\cite[Theorem~12.19]{Isaacs} gives a character with smaller kernel and larger degree.
Qian and Zeng~\cite[Theorem~1.1 and its proof in the preprint]{qian-zeng-2026} obtain a smaller kernel and a larger codegree.
In fact, the character $\xi$ constructed in their proof also has larger degree: for a suitable maximal subgroup $U$, the restriction $\chi_U$ is irreducible and $\xi_U$ contains $\chi_U$ but is not equal to it.
For Theorem~\ref{thm:chain} we must in addition control the height at each step and ensure nondivisibility.

At a step of the induction we work in a quotient $V\rtimes H$ of $G$, with $V$ an elementary abelian $p$-group and $H$ acting faithfully and irreducibly on $V$.
To extend the chain we choose a nonprincipal $\lambda\in\Irr(V)$ and restrict the last character of $H$ to the stabilizer $H_\lambda$.
A constituent of largest degree gives both an upper and a strict lower bound for the degree of the induced character.
The two bounds force the degree and the codegree to increase together.
It remains to choose $\lambda$ so that the new degree does not divide the new codegree.

For a prime $q$ and an integer $a>0$ write $v_q(a)$ for the exponent of $q$ in $a$ and $a_q=q^{v_q(a)}$.
Our choice of $\lambda$ comes from the following orbit theorem applied to the dual of $V$.

\begin{mainthm}\label{thm:orbit}
    Let $p$ be a prime, and let a nontrivial solvable group $H$ act faithfully and irreducibly on a nonzero finite-dimensional $\F_p$-space $W$.
    Then there are $w\in W$ and a prime $q\ne p$ such that
    \begin{equation}\label{eq:orbit}
        |H:H_w|_q^2>|H|_q.
    \end{equation}
\end{mainthm}

Since $q\ne p$, the $q$-part of the group order does not change when we pass from $H$ to $V\rtimes H$.
If $H$ has a normal $p$-complement $K$, then $K\ne1$ since a $p$-group has nonzero fixed points on $W$ and the action is faithful and irreducible.
In this case Yang~\cite[Theorem~1.1]{yang-2026} finds $w$ fixed by a Sylow $p$-subgroup with $|K:K_w|^2>|K|$.
Here $H=KH_w$, so $|H:H_w|=|K:K_w|$ and some $q\mid |K|$ satisfies~\eqref{eq:orbit}.
We do not assume the existence of a normal $p$-complement.

It is important to control the full stabilizer.
For a prescribed nontrivial Sylow $q$-subgroup $R$ of $H$, Xu and Yang~\cite[Theorem~3.2 in the preprint]{xu-yang-2026} give a vector $w$ with $|R_w|\le (|R|/q)^{1/q}$.
However, we have
\begin{equation*}
    |H:H_w|_q=\frac{|R|}{|H_w|_q}\le\frac{|R|}{|R\cap H_w|}=|R:R_w|.
\end{equation*}
Thus even a large $R$-orbit need not suffice.
For example, let $S_3$ permute the coordinates of the plane $x_1+x_2+x_3=0$ over $\F_5$.
The point $(1,1,-2)$ has an orbit of length two under $\langle(1\,3)\rangle$, but its $S_3$-orbit has length three.

For a general group $G$, let $F(G)$ be its Fitting subgroup and let $E(G)$ be the subgroup generated by its components, that is, its subnormal quasisimple subgroups.
A group is quasisimple if it is perfect and its quotient by its centre is nonabelian simple.
The generalized Fitting subgroup is $F^*(G)=F(G)E(G)$.
We put $h^*(1)=0$ and, for $G\ne1$, put
\begin{equation*}
    h^*(G)=1+h^*(G/F^*(G)).
\end{equation*}
For a chief factor $A/B$ of $G$, we denote by $C_G(A/B)$ the kernel of the conjugation action on $A/B$.

\begin{mainthm}\label{thm:generalized}
    Suppose that $G/C_G(A/B)$ is solvable for every abelian chief factor $A/B$ of $G$.
    Then
    \begin{equation*}
        h^*(G)\le |\cdN(G)|+1.
    \end{equation*}
\end{mainthm}

The hypothesis is automatic if $G$ has no abelian composition factors.
For solvable $G$ we have $F^*(G)=F(G)$ and $h^*(G)=h(G)$.
For arbitrary $G$ we cannot argue by taking subgroups, since $A_5$ has generalized Fitting height one and contains $A_4$ of height two.
Instead we pass to a quotient $X$ of the same generalized Fitting height with a unique minimal normal subgroup.
If this subgroup $M$ is nonabelian, results of Gagola~\cite[Lemma~1.2]{gagola-2005} and Qian~\cite[Lemma~2.6 and p.~410]{qian-2012} give $\mu\in\Irr(M)$ and a prime $r$ with $\mu(1)_r^2>|X|_r$.
We show that every irreducible character of $X$ above $\mu$ contributes a degree absent from $X/M$.

\subsection*{Outline of the proof of the orbit theorem}
We seek $w\in W$ and a prime $q\ne p$ such that $|H_w|_q^2<|H|_q$.
Choose $A$ maximal among the abelian normal subgroups of $H$ and put $Q=C_{F(H)}(A)$.
By Lemma~\ref{lem:critical}, $Z(Q)=C_H(Q)=A$ and each Sylow subgroup of $Q$ is elementary abelian modulo its centre.

If $Q=A$, we compare two vectors with the same support in the $A$-isotypic decomposition of $W$.
In Section~\ref{sec:supports} we keep this support small to limit the permutations induced by the stabilizers, while retaining a faithful action of $A$ on the sum of the chosen components.
To control the kernels of the permutation actions, we vary the coefficients modulo the scalar action of $A$.
In Section~\ref{sec:scalars} we obtain vectors $w,w'$ with $|H_w|_q|H_{w'}|_q<|H|_q$ for some prime $q$ dividing $|A|$, so at least one satisfies~\eqref{eq:orbit}.

Suppose now that $Q\ne A$.
We first choose a set $S$ of $Q$-isotypic components on whose sum $A$ acts faithfully.
Let $P$ be the permutation group induced on $S$ by its setwise stabilizer in $H$.
The key is to choose the prime \emph{after} choosing the support.
Using the disjoint bases criterion of Edmonds and Fulkerson~\cite[Theorem~2c]{edmonds-fulkerson-1965} and Lemma~\ref{lem:prime-choice}, we can keep $S$ small enough that $|P|_q<|A_q|$ for some prime $q\mid |A|$, where $A_q$ is the Sylow $q$-subgroup of $A$.
The Sylow $q$-subgroup $Q_q$ of $Q$ may itself be abelian.

For a vector $w$ with support $S$, let $N$ be the kernel of the action of $H_w$ on $S$.
It suffices to arrange that $|N|_q\le |Q_q:A_q|$ and that $(Q_q)_w=1$.
Indeed, since $Q_q$ is normal in $H$, we then have
\begin{equation*}
    |H_w|_q\le |P|_q|N|_q<|Q_q|\le |H:H_w|_q.
\end{equation*}
Thus we can allow nontrivial permutations of the support.
In Section~\ref{sec:kernel} we use complete reducibility and Huppert's order bound on $Q_q/A_q$ to reduce these two conditions to a choice of a line in each of the selected components.

We find these lines by explicit constructions and by estimating the proportion of lines fixed by subgroups of order $q$ in suitable projective semilinear groups.
For every prime divisor of the dimension of a simple $Q$-module over its endomorphism field, the linear part of the local group induces an action on a symplectic space.
Lemma~\ref{lem:local-cr} places each such image in a completely reducible solvable group, so that we can use the order bounds of Wolf~\cite[Theorem~3.1(a)]{wolf-1982} and Yang~\cite[Lemma~2.17]{yang-2010}.
Over the field of seven elements, two small dimensions require a different argument: in dimension two we compare the $2$- and $3$-parts of the same stabilizer, and in dimension three we use two disjoint bases of central weights.
The fields of orders three, five and nine are treated separately in Sections~\ref{sec:scalars} and~\ref{sec:binary}.

In Section~\ref{sec:characters} we deduce Theorem~\ref{thm:chain} from Theorem~\ref{thm:orbit} and then obtain Theorem~\ref{thm:height} by counting degrees.
Sections~\ref{sec:centralizers}--\ref{sec:orbit} contain the proof of Theorem~\ref{thm:orbit}.
Only the proof of Theorem~\ref{thm:generalized} in Section~\ref{sec:generalized} uses the classification of finite simple groups.

\section{Increasing degrees and codegrees}\label{sec:characters}

We first reduce both height problems to quotients with a unique minimal normal subgroup.
We then prove Theorems~\ref{thm:chain} and~\ref{thm:height} assuming Theorem~\ref{thm:orbit}.

\subsection{A quotient of least order}

Inflation from a quotient $X$ of $G$ preserves degrees, kernel quotients and hence codegrees.
In particular $\cdN(X)\subseteq\cdN(G)$, and strict inclusions of kernels are preserved.

Since $h^*=h$ for solvable groups, the following reduction applies both to Theorem~\ref{thm:chain} and to the abelian case of Theorem~\ref{thm:generalized}.

\begin{lemma}\label{lem:least}
    Let $t=h^*(G)\ge2$ and choose a quotient $X$ of $G$ of least order with $h^*(X)=t$.
    Then $X$ has a unique minimal normal subgroup $V$.
    If $V$ is abelian and $X/C_X(V)$ is solvable, then $X=V\rtimes H$, where $V=F(X)$ is elementary abelian and $H$ is solvable of height $t-1$.
    In this case $H$ acts faithfully and irreducibly on $V$.
\end{lemma}

\begin{proof}
    By Murashka and Vasil'ev~\cite[Lemmas~3.4 and~4.1 in the preprint]{murashka-vasilev-2023}, bounded generalized Fitting height is preserved under quotients and subdirect products.
    Thus $X$ has a unique minimal normal subgroup $V$, since otherwise it would be a subdirect product of two proper quotients of height at most $t-1$.

    Suppose that $V$ is abelian and $X/C_X(V)$ is solvable.
    We first exclude $V\le\Phi(X)$.
    Recall that $F^*(X)$ consists of the elements inducing inner automorphisms on every chief factor of $X$; see~\cite[preprint, p.~7, before Lemma~4.2]{murashka-vasilev-2023}.
    By uniqueness, $V$ lies in the denominator of every chief factor other than $V/1$.
    These factors correspond to the chief factors of $X/V$, while the only inner automorphism of $V$ is the identity.
    Thus
    \begin{equation*}
        F^*(X)/V=F^*(X/V)\cap(C_X(V)/V).
    \end{equation*}
    Suppose that $V\le\Phi(X)$.
    By Gasch\"utz's theorem~\cite[III, Satz~3.5]{huppert-1967}, the inverse image of $F(X/V)$ in $X$ is nilpotent.
    Hence $F(X/V)=F(X)/V\le C_X(V)/V$.
    Every component of $X/V$ also lies in $C_X(V)/V$, since its image in the solvable group $X/C_X(V)$ is perfect.
    This gives $F^*(X/V)=F^*(X)/V$ and hence $h^*(X/V)=h^*(X)$, a contradiction.

    Thus $V\cap\Phi(X)=1$ by minimal normality, so $V$ has a complement $H$ by~\cite[III, Hilfssatz~4.4]{huppert-1967}.
    Since $C_H(V)\unlhd X$ and $C_H(V)\cap V=1$, uniqueness gives $C_H(V)=1$.
    Thus $H\cong X/C_X(V)$ is solvable and acts faithfully and irreducibly on the elementary abelian group $V$.
    Now $V\le F(X)\le C_X(V)=V$, so $h(H)=t-1$.
\end{proof}

\subsection{Selecting a constituent}

For an elementary abelian $p$-group $V$, fix a primitive complex $p$th root of unity $\zeta$.
We identify $V^*$ with $\Irr(V)$ via $f\mapsto(v\mapsto\zeta^{f(v)})$, with $\lambda^h(v)=\lambda(v^{h^{-1}})$.
The strict increase in degree will follow from character orthogonality and the faithfulness of the action on any nontrivial dual orbit.

\begin{proposition}\label{prop:affine}
    Let a nontrivial group $H$ act faithfully and irreducibly on a nonzero $\F_p$-space $V$, and put $X=V\rtimes H$.
    Let $1_V\ne\lambda\in\Irr(V)$, $T=H_\lambda$ and $m=|H:T|$.
    For every $\psi\in\Irr(H)$ there is a faithful $\chi\in\Irr(X)$ such that $\psi$ is a constituent of $\chi_H$ and
    \begin{equation*}
        \psi(1)<\chi(1)\le m\psi(1),\qquad
        \cod_H(\psi)<\cod_X(\chi).
    \end{equation*}
    If $m_q^2>|H|_q$ for some prime $q\ne p$, then this $\chi$ belongs to $\IrrN(X)$.
\end{proposition}

\begin{proof}
    The orbit of $\lambda$ spans $V^*$ by irreducibility, so the core of $T$ in $H$ is trivial.
    Write $\psi_T=\sum_j a_j\tau_j$ with distinct irreducible constituents and positive multiplicities.
    Character orthogonality gives
    \begin{equation*}
        \sum_j a_j\le\sum_j a_j^2
        =\frac1{|T|}\sum_{x\in T}|\psi(x)|^2
        <\frac{|H|}{|T|}=m.
    \end{equation*}
    Indeed, if the last inequality were an equality, $\psi$ would vanish outside every conjugate of $T$, hence off the identity, giving $0<\langle\psi,1_H\rangle_H=\psi(1)/|H|<1$.
    For a constituent $\tau$ of largest degree we therefore have $\psi(1)<m\tau(1)\le m\psi(1)$.

    The inertia group of $\lambda$ in $X$ is $VT$.
    Since $T$ fixes $\lambda$, the rule $\widehat\lambda(vx)=\lambda(v)$ for $v\in V$ and $x\in T$ defines a linear extension of $\lambda$.
    Inflate $\tau$ to $VT$ and put
    \begin{equation*}
        \chi=\Ind_{VT}^{X}(\widehat\lambda\tau).
    \end{equation*}
    By the Clifford correspondence~\cite[Theorem~6.11]{Isaacs}, $\chi$ is irreducible.
    Since $X=(VT)H$ and $VT\cap H=T$, the Mackey formula~\cite[Problem~5.2]{Isaacs} gives $\chi_H=\Ind_T^H\tau$, proving the constituent assertion and both degree bounds.

    Since $\lambda$ occurs in $\chi_V$, irreducibility of the action gives $\ker\chi\cap V=1$.
    Hence $\ker\chi\le C_X(V)=V$ and $\chi$ is faithful.

    Since $\chi(1)\le m\psi(1)$ and $m<|V|$, faithfulness gives $\cod_X(\chi)>|H|/\psi(1)\ge\cod_H(\psi)$; compare Qian and Zeng~\cite[Lemma~2.3 in the preprint]{qian-zeng-2026}.
    Finally, if $q\ne p$ satisfies the hypothesis, then
    \begin{equation*}
        \chi(1)_q^2=m_q^2\tau(1)_q^2\ge m_q^2>|H|_q=|X|_q.
    \end{equation*}
    In particular, $\chi(1)^2$ does not divide $|X:\ker\chi|$.
\end{proof}

\subsection{The induction on height}

\begin{proof}[Proof of Theorem~\ref{thm:chain} assuming Theorem~\ref{thm:orbit}]
    We argue by induction on $t$.
    If $t=1$, then $G$ is a nontrivial nilpotent group.
    A nontrivial solvable group has nontrivial abelianization, hence a quotient of prime order.
    Inflate a nonprincipal linear character of this quotient.
    Its kernel quotient is cyclic of prime order and hence has height one.

    Let $t\ge2$ and choose $X$ as in Lemma~\ref{lem:least}.
    Since $X$ is solvable, its minimal normal subgroup $V$ is abelian and the lemma gives $X=V\rtimes H$ with $h(H)=t-1$.
    By induction there are characters $\psi_1,\ldots,\psi_{t-1}$ of $H$ with the asserted properties.
    Inflate them to $X$ via $X/V\cong H$.
    Their kernels now contain $V$, and their degrees, codegrees and kernel quotients are unchanged.
    In particular, the last kernel properly contains $1$.

    The group $H$ is solvable and nontrivial since $h(H)=t-1\ge1$.
    Apply Theorem~\ref{thm:orbit} to $H$ on $V^*$.
    The resulting functional corresponds to a nonprincipal $\lambda\in\Irr(V)$, since an orbit of length one cannot satisfy~\eqref{eq:orbit}.
    Use Proposition~\ref{prop:affine} with $\psi=\psi_{t-1}$ to obtain a faithful $\chi\in\IrrN(X)$.
    Its degree and codegree are both strictly larger than those of the last inflated character, and its kernel is properly contained in that character's kernel.
    Also $h(X/\ker\chi)=h(X)=t$.
    Append $\chi$ to the chain and inflate the entire chain to $G$.
    The observations at the beginning of this section give every required assertion.
\end{proof}

\begin{proof}[Proof of Theorem~\ref{thm:height}]
    For $G=1$ we have $h(G)=0$.
    For $G\ne1$, Theorem~\ref{thm:chain} supplies $h(G)-1$ pairwise distinct degrees in $\cdN(G)$.
    For sharpness, $S_4$ has Fitting series $1<V_4<A_4<S_4$ and ordinary character degrees $1,2,3$.
    Since linear characters never contribute, the bound forces $\cdN(S_4)=\{2,3\}$.
\end{proof}

\section{Centralizers and the defining characteristic}\label{sec:centralizers}

In the proof of Theorem~\ref{thm:orbit} we shall bound the $q$-part of a point stabilizer using a permutation action and a linear action in characteristic $q$.
For the permutation action we use Legendre's formula: for every prime $r$ and integer $j\ge1$ we have
\begin{equation}\label{eq:factorial}
    v_r(j!)=\sum_{i\ge1}\lfloor j/r^i\rfloor
    =\frac{j-s_r(j)}{r-1}\le\frac{j-1}{r-1},
\end{equation}
where $s_r(j)$ is the sum of the base-$r$ digits of $j$.

\subsection{The centralizer of an abelian normal subgroup}

For any group $L$ let $O_r(L)$ denote its largest normal $r$-subgroup.
We use the standard facts that $F(N)=N\cap F(L)$ for $N\unlhd L$ and that $C_L(F(L))\le F(L)$ for solvable $L$.

\begin{lemma}\label{lem:critical}
    Let $L$ be solvable, choose $A$ maximal by inclusion among the abelian normal subgroups of $L$, and put $C=C_L(A)$ and $Q=C_{F(L)}(A)$.
    For each prime $r$, denote the Sylow $r$-subgroups of $A$ and $Q$ by $A_r$ and $Q_r$, respectively.
    Then
    \begin{equation}\label{eq:critical}
        F(C)=Q,\qquad Z(Q)=C_L(Q)=A,
    \end{equation}
    and $Q_r/A_r$ is elementary abelian.
\end{lemma}

\begin{proof}
    The subgroup $C$ is normal in $L$, so $F(C)=F(L)\cap C=Q$.
    As $A$ is abelian and normal, it lies in $F(L)$ and in $Z(Q)$.
    Since $Z(Q)$ is abelian and normal in $L$, maximality yields $A=Z(Q)$.
    Now $C_L(Q)\le C$ and $C_C(F(C))\le F(C)$.
    It follows that $C_L(Q)\le Q$, so $C_L(Q)=Z(Q)$.

    Put $P=Q_r$, so $Z(P)=A_r$.
    The subgroup $Z(\Phi(P))$ is characteristic in $P$ and hence in $Q$, so it is normal in $L$.
    Since $P$ centralizes $A$, maximality of $A$ gives $Z(\Phi(P))\le A\cap P=Z(P)$.
    By Flavell~\cite[Lemma~3.2]{flavell-2016}, we have $\Phi(P)\le Z(P)$, whence $Q_r/A_r=P/Z(P)$ is elementary abelian.
\end{proof}

\subsection{The order in the defining characteristic}

For a prime $r$ and $j\ge1$, let $J\le\GL_j(r)$ be solvable and completely reducible.
Huppert's bounds~\cite[S\"atze~13 and~14]{huppert-1957} give
\begin{equation}\label{eq:prime-field}
    v_r(|J|)\le j-1.
\end{equation}
Indeed, for odd $r$ the bound is $\max\{0,3j/r-1\}$ and for $r=2$ it is $j-1$.

For the small fields in Sections~\ref{sec:binary} and~\ref{sec:orbit} we use a sharper estimate.

\begin{lemma}\label{lem:small-images}
    Let $K$ be a solvable group acting faithfully and completely reducibly on an $n$-dimensional $\F_2$-space.
    If the image on each simple summand is a section of $S_5$, then $|K|_r\le r^{n/2}$ for $r=2,3$.
\end{lemma}

\begin{proof}
    It suffices to multiply the bounds for the images on the simple summands.
    Let $G$ be a nontrivial such image in dimension $j$, so $j\ge2$ and $|G|_3\le3$.
    Since $O_2(G)=1$, the order of $F(G)$ divides $15$.
    It cannot be $15$, since a group of that order is cyclic and no element of $S_5$ has order divisible by $15$.
    Hence $F(G)$ has prime order $\ell=3$ or $5$, and $G/F(G)$ embeds in $\Aut(F(G))$.
    As $\ell\mid|\GL_j(2)|$, we have $j\ge2$ or $4$, respectively, so $|G|_2\le\ell-1\le2^{j/2}$.
\end{proof}

\section{Central weights and point stabilizers}\label{sec:structure}

We now specialize the preceding structure to the action in Theorem~\ref{thm:orbit}.
Unless otherwise specified, $H$ and $W$ satisfy its hypotheses, and $p$ is the characteristic of $W$.
Our goal is to find a vector $w$ and a prime $q\ne p$ such that $|H_w|_q^2<|H|_q$, which is equivalent to~\eqref{eq:orbit}.

\subsection{The common kernel of two actions}

Fix $A,C,Q$ as in Lemma~\ref{lem:critical} with $L=H$.
The fixed-point space of $O_p(H)$ on $W$ is nonzero and $H$-invariant, so $O_p(H)=1$.
In particular $F(H)$ is a $p'$-group, and $A\ne1$ since $H$ is nontrivial and solvable.
If $Q=A$, then $C=A$ by~\eqref{eq:critical}; we treat this case in Section~\ref{sec:scalars}.

Suppose now that $Q\ne A$.
For the moment let $q$ be any prime divisor of $|A|$.
We shall choose $q$ only after selecting the support of our vector.
Put
\begin{equation*}
    T=Q_q,\qquad Z=Z(T)=A_q,\qquad B=\Omega_1(Z),\qquad D=T/Z,
\end{equation*}
where $\Omega_1(Z)=\{z\in Z:z^q=1\}$.
As $T$ is characteristic in $Q$, it is normal in $H$, and $D$ is elementary abelian by Lemma~\ref{lem:critical}.
Write $d=\dim_{\F_q}B$ and $n=\dim_{\F_q}D$.
We have $d>0$ and $q\ne p$, but $n$ may be zero.
We separate the actions on $B$ and $D$ by setting
\begin{equation*}
    L=C_H(B),\qquad X=\{x\in L:[T,x]\le Z\}.
\end{equation*}
Thus $T\le X\le L$, both $X$ and $L$ are normal in $H$, and $X$ is the kernel of $L$ on $D$.

\begin{lemma}\label{lem:reduction}
    The $\F_q[L/X]$-module $D$ is faithful and completely reducible.
    In particular, $O_q(L/X)=1$ and $|L:X|_q\le q^n$, with strict inequality if $n>0$.
\end{lemma}

\begin{proof}
    Faithfulness follows from the definition of $X$, so we may assume $n>0$.
    Let $M/Z$ be the sum of the simple $L$-submodules of $D$.
    Since $L\unlhd H$, we have $M\unlhd H$.
    Now $A$ centralizes $M$ and $AZ(M)$ is abelian and normal in $H$.
    Maximality of $A$ gives $Z(M)=Z$, since $Z\le Z(M)\le A\cap T=Z$.
    If $C_T(M)/Z$ were nonzero, it would contain a simple $L$-submodule of $D$, contrary to $C_T(M)\cap M=Z$.

    Since $T/Z$ is elementary abelian, $[x,y]^q=[x^q,y]=1$ for $x,y\in T$.
    Thus the commutator map gives an $L$-equivariant embedding
    \begin{equation*}
        D\longrightarrow\operatorname{Hom}_{\F_q}(M/Z,B),\qquad
        xZ\longmapsto(yZ\mapsto[x,y]).
    \end{equation*}
    As $L$ centralizes $B$, the target is the direct sum of $d$ copies of the dual of $M/Z$.
    It is completely reducible, and so is $D$.
    A normal $q$-subgroup of $L/X$ acts trivially on each simple summand, hence is trivial.
    The strict bound now follows from~\eqref{eq:prime-field}.
\end{proof}

We shall also need the action of $C=C_H(A)$ on $D$ when $T$ is the only nonabelian Sylow subgroup of $Q$.
In this case $Q=T\times A_{q'}$, where $A_{q'}$ is the Hall $q'$-subgroup of $A$, and
\begin{equation}\label{eq:linear-order}
    C\cap X=Q,\qquad O_q(C/Q)=1,\qquad v_q(|C/Q|)<n.
\end{equation}
Indeed, put $R=C\cap X\ge Q$.
Since $[Q,R]\le A\le Z(R)$, the three subgroups lemma~\cite[III, Hilfssatz~1.10(b)]{huppert-1967} gives $R'\le C_H(Q)=A$.
Thus $R$ is nilpotent and lies in $F(C)=Q$.
Now $C/Q\cong CX/X\unlhd L/X$ acts faithfully and completely reducibly on $D$ by Clifford's theorem and Lemma~\ref{lem:reduction}, giving the remaining claims.

\subsection{Projective images and fixed lines}

By Clifford's theorem~\cite[V, 17.3]{huppert-1967}, $W=\bigoplus_{i\in I}W_i$ with $H$ transitive on the $Q$-isotypic components $W_i$.
Choose a simple $Q$-submodule $U_i$ of each $W_i$, with representation $\rho_i$.
By Schur's lemma and Wedderburn's little theorem we may identify the isomorphic fields $\End_Q(U_i)$ with $E=\F_s$.
Put $m=\dim_E U_i$.
The group $A=Z(Q)$ acts by scalars; write $\alpha_i\colon A\to E^\times$ for its scalar character on $U_i$ and $\lambda_i=\alpha_i|_Z$.
Write $D_i$ and $D_{i,\ell}$ for the images of $Q$ and $Q_\ell$ in $\PGL(U_i)$, respectively.
We call the elements of $D_i$ \emph{directions}.

For $h\in H$ compose $h|_{U_i}$ with a $Q$-isomorphism $U_i^h\to U_{i^h}$ to obtain $f_i(h)\colon U_i\to U_{i^h}$ satisfying
\begin{equation}\label{eq:intertwiner}
    \rho_i(v)f_i(h)=f_i(h)\rho_{i^h}(v^h)
\end{equation}
for all $v\in Q$.
The map $f_i(h)$ is semilinear since it conjugates the endomorphism fields.
By Schur's lemma its projective class $\theta_i(h)$ is well defined and $\theta_i(h)\theta_{i^h}(g)=\theta_i(hg)$ for $g\in H$.
If $0\ne w_i\in U_i$ and $w_i^h\in U_{i^h}$, simplicity gives $U_i^h=U_{i^h}$, so $\theta_i(h)$ sends $Ew_i$ to $Ew_i^h$.

Identifying $\mu_q$ with the additive group of $\F_q$, we see by faithfulness and transitivity that the $\lambda_i|_B$ are nonzero and span $B^*$.
By~\eqref{eq:intertwiner}, $f_i(h)$ transports directions and satisfies $\lambda_{i^h}(z^h)=\lambda_i(z)^\sigma$ for $z\in Z$, where $\sigma$ is its field part.
Thus $H$ permutes the lines of the restricted weights independently of the field identifications.

\begin{lemma}\label{lem:local}
    For each prime $\ell$, we have $D_{i,\ell}\ne1$ exactly when $Q_\ell$ is nonabelian.
    In this case $\ell\mid s-1$ and scalar commutation makes $D_{i,\ell}$ a symplectic $\F_\ell$-space.
    In particular, $D_{i,q}$ is the quotient of $D$ by the radical of $(vZ,wZ)\mapsto\lambda_i([v,w])$.
    Moreover,
    \begin{equation*}
        |D_i|=m^2,\qquad C_{\PGL(U_i)}(D_i)=D_i.
    \end{equation*}
\end{lemma}

\begin{proof}
    Put $P=\rho_i(Q_\ell)$.
    Since the other Sylow factors of $Q$ centralize $Q_\ell$, Schur's lemma gives $Z(P)=P\cap E^\times$.
    Thus $D_{i,\ell}\cong P/Z(P)$ is a quotient of $Q_\ell/A_\ell$ and hence elementary abelian by Lemma~\ref{lem:critical}.
    If $P$ is abelian, the normal subgroup $Q_\ell'$ of $H$ fixes $U_i$ pointwise and hence all of $W$, so $Q_\ell'=1$.
    Otherwise Huppert~\cite[III, Satz~13.7]{huppert-1967} gives $|P'|=\ell$ and the asserted symplectic form.
    In particular $\ell\mid s-1$ since $P'\le E^\times$.
    For $\ell=q$ the form pulls back to the stated pairing on $D$.

    Over $\overline E$ the full inverse image of $D_i$ acts irreducibly since $\End_Q(U_i)=E$.
    Its centre is therefore scalar, and $p\nmid m$ by the degree divisibility theorem for the $p'$-group $Q$.
    Brion~\cite[Lemma~2.6(i)--(ii)]{brion-2013} now gives the two equalities and a basis of the matrix algebra consisting of representatives of the directions.
    Both the basis assertion and the centralizer equality descend to $E$, since changing the lifts only rescales them.
\end{proof}

We record a consequence used for the small fields.
If $J\subseteq I$ indexes weights whose restrictions span $B^*$, the natural maps give a $C$-equivariant embedding
\begin{equation}\label{eq:central-embedding}
    D\hookrightarrow\bigoplus_{i\in J}D_{i,q}.
\end{equation}
Indeed $C$ preserves the defining forms, and an element in the common radical lifts to $g\in T$ with $[g,T]\le B$ annihilated by every selected weight, so $g\in Z$.

If $T$ is the only nonabelian Sylow subgroup of $Q$, then $D_i=D_{i,q}$ and $m$ is a positive power of $q$.
Write $\ell_t(j)=(t^j-1)/(t-1)$ for the number of lines in $\F_t^j$ and $\PGammaL(U_i)$ for the semilinear group modulo scalars.

\begin{lemma}\label{lem:fixed}
    Every lift of a nonidentity element of $D_{i,\ell}$ has $\ell$ distinct eigenvalues over $\overline E$, each of multiplicity $m/\ell$.
    An element of order $q$ in $\PGammaL(U_i)$ with nontrivial field part fixes exactly $\ell_u(m)$ lines, where $s=u^q$.
    These are the lines defined over $\F_u$ in a suitable basis.
\end{lemma}

\begin{proof}
    The lift has scalar $\ell$th power and $\ell\ne p$, so it is diagonalizable over $\overline E$.
    By nondegeneracy it is conjugate to itself times a primitive $\ell$th root of unity, giving the asserted multiplicities.

    In the second case the field part has order $q$ and fixed field $\F_u$.
    A semilinear lift $g$ satisfies $g^q=cI$ with $c\in\F_u^\times$, so we may rescale it to have order $q$ by surjectivity of the norm.
    By~\cite[Theorem~2.2]{cmpz-2019}, $g$ fixes an $E$-basis pointwise.
    Normalizing one coordinate to $1$ shows that precisely the $\F_u$-rational lines are fixed.
\end{proof}

\subsection{Regular orbits on lines}

Suppose that $T$ is the only nonabelian Sylow subgroup of $Q$.
The absence of a regular orbit on lines forces equality in the orbit bound for abelian quotients.

For $i\in I$ let $R_i=E^\times\rho_i(Q)$ be the full inverse image of $D_i$ in $\GL(U_i)$.
For $0\ne v\in U_i$, projection gives an isomorphism
\begin{equation}\label{eq:line-stabilizer}
    (R_i)_v\cong (D_i)_{Ev},
\end{equation}
since each direction stabilizing $Ev$ has a unique lift fixing $v$.
Write $\mathcal D$ and $\mathcal Q$ for the dihedral and quaternion groups of order eight, and $\circ$ for the central product identifying the central involutions.

\begin{lemma}\label{lem:regular-lines}
    There is a line with trivial $D_i$-stabilizer except in the following cases, all with $q=2$:
    \begin{equation*}
        (s,m,R_i)=(3,2,\mathcal D),\quad
        (3,4,\mathcal D\circ\mathcal Q),\quad
        (5,2,C_4\circ\mathcal D).
    \end{equation*}
    In each exception every line stabilizer in $D_i$ has order two.
\end{lemma}

\begin{proof}
    Since $R_i=E^\times\rho_i(Q)$, it is nilpotent and acts faithfully and irreducibly on the underlying $\F_p$-space $U_i$.
    By Schur's lemma and Lemma~\ref{lem:local}, $Z(R_i)=E^\times$ and $|R_i'|=q$.
    If no line has trivial stabilizer in $D_i$, every nonzero vector has stabilizer of order at least $q$ in $R_i$ by~\eqref{eq:line-stabilizer}.
    Thus the largest vector orbit has length at most $|R_i|/q=|R_i:R_i'|$.
    The reverse inequality is the orbit theorem of Keller and Yang~\cite[Theorem~1.1]{keller-yang-2016}.
    The equality classification of \c{C}{\i}narc{\i} and Keller~\cite[Theorem~A]{cinarci-keller-2024} gives exactly the three possibilities listed above, since $|Z(R_i)|=s-1$ and $|U_i|=s^m$.
    Conversely, in these three cases Passman~\cite[Lemma~1.5(i)]{passmanExceptional32transitive1969} gives $|(R_i)_v|=2$ for every $v\ne0$, so~\eqref{eq:line-stabilizer} completes the proof.
\end{proof}

\section{Choosing a support and a prime}\label{sec:supports}

We return to the action of $A$ on $W$, including the case $Q=A$.
In Section~\ref{sec:scalars} we shall compare vectors supported on a small number of $A$-isotypic components.
We need $A$ to act faithfully on their sum and, when possible, its odd part to act faithfully even after any one component is removed.
For $Q\ne A$ we shall also need a short support in the finer decomposition into $Q$-isotypic components.

\subsection{Weights and their restrictions}

Write $W=\bigoplus_{\alpha\in\Omega}V_\alpha$ for the $A$-isotypic decomposition and put $t_0=|\Omega|$.
Since $A$ is abelian, the algebra it generates on each $V_\alpha$ is a field.
By Clifford's theorem $H$ permutes the components transitively, so we may identify these fields with a common field $E_A$.
Write $\alpha\colon A\to E_A^\times$ for the scalar weight on $V_\alpha$.

For each prime $\ell$ put
\begin{equation*}
    B_\ell=\Omega_1(A_\ell),\qquad d_\ell=\dim_{\F_\ell}B_\ell,\qquad a_\ell=v_\ell(|A|).
\end{equation*}
If $d_\ell>0$, faithfulness gives $\mu_\ell\le E_A^\times$.
In this case identify $\mu_\ell$ with the additive group of $\F_\ell$ and view $\alpha_\ell=\alpha|_{B_\ell}$ as an element of the dual space $B_\ell^*$.
Conjugation by $H$ permutes the weights up to field automorphisms, which act on $\mu_\ell$ by scalars.
Thus $H$ preserves the rank function of $(\alpha_\ell)_{\alpha\in\Omega}$.
When $d_\ell=0$ we take all $\alpha_\ell$ to be zero.

When $Q\ne A$ we may instead use the family $(\alpha_i)_{i\in I}$ of Section~\ref{sec:structure}.
The same rank invariance holds by~\eqref{eq:intertwiner}, even if several components have the same weight.
In the selection argument below, $\Omega$ denotes either index set, $t_0=|\Omega|$, and we distinguish weights by their indices.

We say that $S\subseteq\Omega$ \emph{detects} a subgroup $U\le A$ if $U\cap\bigcap_{\alpha\in S}\ker\alpha=1$.
Thus $S$ detects $A$ if and only if the $\alpha_\ell$ with $\alpha\in S$ span $B_\ell^*$ for every $\ell$, since a nontrivial common kernel contains an element of prime order.
The support of $w\in W$ consists of the indices of its nonzero components, so $A_w=1$ if its support detects $A$.
A member of $S$ is \emph{deletable at $\ell$} if its removal leaves rank $d_\ell$.
If $d_\ell<t_0$, every member of $\Omega$ is deletable at $\ell$: by transitivity a basis omitting one index can be translated to omit any prescribed index.

\subsection{A short support}

To make every selected weight deletable at an odd prime $\ell$, it suffices to retain two disjoint bases of $B_\ell^*$.
The difficulty is to do this without adding $d_2$ more weights to detect $B_2$.
We use the disjoint bases criterion of Edmonds and Fulkerson~\cite[Lemma~1 and Theorem~2c]{edmonds-fulkerson-1965} in its vector form.
The vector families may be defined over different fields.

Set $y=\sum_{\ell>2}d_\ell$, where $\ell$ runs over primes.

\begin{proposition}\label{prop:support}
    Let $k\in\{1,2\}$.
    There is a set $S\subseteq\Omega$ detecting $A$ with $|S|\le\max\{d_2,ky\}$.
    If $ky\le t_0$, we can choose $S$ to contain $k$ bases of $B_\ell^*$ for each odd prime $\ell$ dividing $|A|$, with all $ky$ indices distinct.
    If $k=2$ and $d_\ell<t_0$ for every odd prime $\ell$, we can make every member of $S$ deletable at every odd prime.
\end{proposition}

\begin{proof}
    If $ky>t_0$, take $S=\Omega$ and use transitivity for the last assertion.
    Otherwise put $m_0=\max\{d_2,ky\}$.
    For each prime $\ell\mid |A|$ let $M_\ell$ be the vector matroid on $\Omega$ of the weights restricted to $B_\ell$, taking $M_2$ to have rank zero if $A$ has odd order.
    A set is independent in the dual of $M_2$ precisely when its complement detects $B_2$.
    Take this dual truncated to rank $t_0-m_0$, together with $k$ copies of $M_\ell$ for every odd prime $\ell\mid |A|$.
    Write $r_j$ for their rank functions, starting with $j=0$ for the truncated dual.
    Their total rank is $t_0-m_0+ky\le t_0$.
    For $J\subseteq\Omega$, a uniformly chosen $H$-translate of a basis of the $j$th matroid meets $J$ in $r_j(\Omega)|J|/t_0$ indices on average.
    Each such intersection is independent, so $r_j(J)\ge r_j(\Omega)|J|/t_0$.
    Thus
    \begin{equation*}
        \sum_j\bigl(r_j(\Omega)-r_j(J)\bigr)\le t_0-|J|.
    \end{equation*}
    The cited criterion gives pairwise disjoint bases $I_j$.

    Put $S=\Omega\setminus I_0$.
    Then $|S|=m_0$, and $S$ detects $B_2$.
    The bases at the odd primes all lie in $S$, so $S$ detects $A$.
    If $k=2$, at least one basis at each odd prime survives any single deletion.
\end{proof}

\begin{lemma}\label{lem:prime-choice}
    Let $S$ detect $A$ with $|S|\le\max\{d_2,2y\}$, and let $P$ be the permutation group induced on $S$ by its setwise stabilizer in $H$.
    There is a prime $q\mid |A|$ such that $|P|_q<q^{d_q}$.
    We may take $q=2$ if $|S|=d_2$, and we may take $q$ odd if $|S|\le2y$.
\end{lemma}

\begin{proof}
    When $|S|=d_2$, we have $|P|_2\le(d_2!)_2<2^{d_2}$ by~\eqref{eq:factorial}.
    When $|S|\le2y$, apply Dixon's bound~\cite[Theorem~$1'$]{dixon-1967} to a Hall $2'$-subgroup of $P$.
    We obtain
    \begin{equation*}
        |P|_{2'}\le3^{(|S|-1)/2}<3^y\le\prod_{\ell>2}\ell^{d_\ell},
    \end{equation*}
    so at least one odd prime has the required property.
\end{proof}

\section{Comparing two choices of coefficients}\label{sec:scalars}

Here $\Omega$ again indexes the $A$-isotypic components.
We compare two vectors with the same support $S\subseteq\Omega$ detecting $A$ as in Section~\ref{sec:supports}.
Choose $0\ne u_\alpha\in V_\alpha$ for $\alpha\in S$ and, for $z\in M=(E_A^\times)^S$, put
\begin{equation*}
    w_z=\sum_{\alpha\in S}z_\alpha u_\alpha,\qquad w=w_1.
\end{equation*}

\subsection{The product of two stabilizers}

Let $R$ be the subgroup of $H$ preserving each line $E_Au_\alpha$ setwise and assume $R\cap Q=A$.
Since $A$ generates $E_A$ on each component, $R$ acts on each coordinate by a field automorphism followed by scalar multiplication.
The field parts have common kernel $R_0=R\cap C$: if they are trivial for $g\in R$, every selected weight kills $[A,g]$.
Thus $K=R/R_0$ embeds in $\Gal(E_A/\F_p)^S$.
Let $J\le M$ be the group of translations induced by $R_0$ and $D_0$ the kernel of this action.
We identify $A$ with its image in $J$ since $S$ detects $A$.
Since $R_0\unlhd R$, the field automorphisms alone preserve $J$.
For this action put $T_0(z)=\{k\in K\mid z^kz^{-1}\in J\}$, the stabilizer of $zJ$.

Write $P$ for the permutation group induced on $S$ by its setwise stabilizer in $H$.
For any prime $q$ we claim that
\begin{equation}\label{eq:two-points}
    \frac{|H_w|_q |H_{w_z}|_q}{|H|_q}
    \le\frac{|P|_q |D_0|_q |T_0(z)|_q}{|Q:A|_q |J|_q}.
\end{equation}
The kernels of $H_w$ and $H_{w_z}$ on $S$ are $R_w$ and $R_{w_z}$.
They project onto subgroups $K_1,K_2$ of $K$ with common kernel $D_0$, since translations act freely.
For $k\in K_1\cap K_2$, one lift fixes the tuple $1$ and sends $z$ to $z^k$, while another fixes $z$.
Their actions differ by a translation in $J$, so $k\in T_0(z)$.
Thus $|K_1||K_2|$ divides $|K||T_0(z)|$ since $K$ is abelian.
Also $QR$ fixes $S$ pointwise, so $|P||QR|=|P||Q:A||R|$ divides $|H|$.
Using $|H_w|_q\le |P|_q |D_0|_q |K_1|_q$ and the analogous bound for $w_z$, we obtain~\eqref{eq:two-points} from $|R|=|D_0||J||K|$.

\subsection{Choosing the prime and the coefficient ratio}

\begin{proposition}\label{prop:torus}
    If $Q=A$, then~\eqref{eq:orbit} holds for some prime dividing $|A|$.
    If $Q$ is a nonabelian $2$-group and $s=9$ in Lemma~\ref{lem:local}, then~\eqref{eq:orbit} holds with $q=2$.
\end{proposition}

\begin{proof}
    We first choose $S$ and $q\mid |A|$ so that $|P|_q<q^{d_q}$ and every selected weight is deletable at each prime $\ell>q$.
    If $d_q=t_0$ for some odd prime $q$, take the largest such $q$ and put $S=\Omega$.
    This works by transitivity and $|P|_q\le(t_0!)_q<q^{d_q}$.
    Otherwise apply Proposition~\ref{prop:support} with $k=2$ and Lemma~\ref{lem:prime-choice}.

    If $Q=A$, then $C=A$ by~\eqref{eq:critical}, so any choice of the $u_\alpha$ gives $R\cap Q=A$, $J=A$ and $D_0=1$.

    In the second case $y=0$ and $E_A\subseteq E=\F_9$, so $|S|=d_2$ and $M$ is a $2$-group.
    In each selected $V_\alpha$ take a simple $Q$-submodule $U_i$.
    Since $s=9$, Lemma~\ref{lem:regular-lines} gives an $E$-line in $U_i$ with trivial $D_i$-stabilizer.
    Choose $u_\alpha$ on this line.
    Each $x\in R\cap Q$ fixes the $E_A$-line through $u_\alpha$ and hence the $E$-line, so $x$ acts by scalars on the selected $U_i$.
    Thus all selected weights kill $[Q,x]\le A$.
    Hence $x\in Z(Q)=A$, as required.

    In both cases $J_{2'}=A_{2'}$ and $D_0\hookrightarrow C/Q$ since $D_0\cap Q=D_0\cap A=1$.
    Thus $|D_0|_q\le|Q:A|_q$ by~\eqref{eq:linear-order} in the second case and trivially in the first.
    By~\eqref{eq:two-points} and our bound on $|P|_q$, it suffices to choose $z$ with
    \begin{equation*}
        |T_0(z)|_q\le |J|_q/q^{d_q}.
    \end{equation*}

    Let $K_q$ be the Sylow $q$-subgroup of $K$.
    By Camina and Camina~\cite[Lemma~2]{camina-camina-2006}, the group induced by $K_q$ on $M_{q'}/J_{q'}$ has a regular orbit.
    Choose the $q'$-part of $zJ$ in this orbit and let the $q$-part of each $z_\alpha$ generate the Sylow $q$-subgroup of $E_A^\times$.
    Then $U=K_q\cap T_0(z)$ acts trivially on $M_{q'}/J_{q'}$.
    For every prime $\ell>q$, each coordinate subgroup of $M_\ell$ embeds in $M_\ell/J_\ell$ since $J_\ell=A_\ell$ and the other weights detect $A_\ell$.
    Thus $U$ fixes $M_\ell$ pointwise for $\ell>q$.
    The same holds for $\ell<q$ since the automorphism group of a cyclic $\ell$-group has order prime to $q$ and the action is coordinatewise.

    Consequently $U$ fixes $M_{q'}$ pointwise and $(z^q)^U\subseteq z^q J_q^q$.
    An element of $U$ fixing $z^q$ fixes every $q$th power in every coordinate by our choice of the $q$-parts.
    But a nontrivial field automorphism of $q$-power order has fixed field of order $u$ with $|E_A|\ge u^q$, and $(u^q-1)/(u-1)>q$.
    Its fixed subgroup in $E_A^\times$ cannot contain all $q$th powers.
    Hence
    \begin{equation*}
        |T_0(z)|_q=|U|=|(z^q)^U|\le |J_q^q|
        =\frac{|J|_q}{|\Omega_1(J_q)|}\le\frac{|J|_q}{q^{d_q}}.
        \qedhere
    \end{equation*}
\end{proof}

\section{The fields of three and five elements}\label{sec:binary}

Assume that $T=Q_2$ is the only nonabelian Sylow subgroup of $Q$ and that $s=3$ or $5$ in Lemma~\ref{lem:local}.
Then $E_A=E=\F_p$, so $A$ embeds in a product of cyclic groups of order $s-1$.
Consequently $A$ is a $2$-group, $Q=T$ and $Z=A$.
In the three exceptions of Lemma~\ref{lem:regular-lines} we choose local involutions so that their fixed vectors have a small common stabilizer in $Q$.

Retain $B=\Omega_1(A)$, $D=Q/A$, $d=\dim_{\F_2}B$ and $n=\dim_{\F_2}D$.
Put
\begin{equation*}
    K=C/Q,\qquad b_0=v_2(|K|),\qquad u=a_2-d.
\end{equation*}
Thus $u=\log_2|A:B|\ge0$.
By~\eqref{eq:linear-order}, $K$ acts faithfully and completely reducibly on $D$, $O_2(K)=1$ and $b_0<n$.
Choose $S\subseteq I$ such that the $\lambda_i|_B$ for $i\in S$ form a basis of $B^*$.
These $d$ weights detect $A$.
For $i\in S$ let $\pi_i\colon D\to D_i$ be the quotient map of Lemma~\ref{lem:local}.
By~\eqref{eq:central-embedding} we identify $D$ with a $K$-submodule of $\bigoplus_{i\in S}D_i$ via the $\pi_i$.

\begin{lemma}\label{lem:binary-cost}
    For $i\in S$ choose $0\ne w_i\in U_i$ and set $w=\sum_{i\in S}w_i$ and $h=\log_2|Q_w|$.
    If $b_0+2h\le n+u$, then $|H_w|_2^2<|H|_2$.
\end{lemma}

\begin{proof}
    Since $E_A$ is the prime field, an element of $H_w$ fixes each selected $A$-component if and only if it fixes each selected weight.
    As these weights detect $A$, the kernel of this permutation action is $C_w$.
    Thus $H_w/C_w$ embeds in $S_d$, while $C_w/Q_w$ embeds in $K$.
    By~\eqref{eq:factorial} and the hypothesis,
    \begin{equation*}
        |H_w|_2\le 2^{h+b_0+d-1}<2^{n+d+u-h}=|Q:Q_w|\le |H:H_w|_2,
    \end{equation*}
    where the last inequality follows from $Q\unlhd H$.
\end{proof}

Since $A_w=1$, we can view $Q_w$ as a subspace of $D$.
Its image under $\pi_i$ stabilizes $Ew_i$, so $h=0$ if each chosen line has trivial $D_i$-stabilizer.

\subsection{The exceptional cases}

Assume that we are in one of the three exceptions of Lemma~\ref{lem:regular-lines}.
Put $\widehat D_i=R_i/\{\pm I\}$.
In all three cases $R_i$ has exponent four and its squares lie in $\{\pm I\}$, so $\widehat D_i$ is an $\F_2$-space.
Let $\Sigma_i$ be the set of images in $D_i$ of the noncentral involutions of $R_i$.
By Passman~\cite[Lemmas~1.2 and~1.3(iii)]{passmanExceptional32transitive1969}, these involutions generate $R_i$, so their images span both $\widehat D_i$ and $D_i$.
The same results give the following data, with $k=\dim_{\F_2}\widehat D_i$:
\begin{equation*}
    \begin{array}{c|c|c|c|c}
        s&m&R_i&|\Sigma_i|&k\\ \hline
        3&2&\mathcal D&2&2\\
        3&4&\mathcal D\circ\mathcal Q&5&4\\
        5&2&C_4\circ\mathcal D&3&3
    \end{array}
\end{equation*}
A nonzero direction $(gA)\pi_i$ belongs to $\Sigma_i$ exactly when $\lambda_i(g^2)$ is a square in $E^\times$.
Thus $K$ preserves $\Sigma_i$ since $C$ centralizes $A$.

The image of $K$ on each $D_i$ acts faithfully on the spanning set $\Sigma_i$.
In the first case $|\Sigma_i|=2$, so $K$ is a $2$-group by~\eqref{eq:central-embedding} and $O_2(K)=1$ gives $b_0=0$.
In the other two cases every simple summand of $D$ embeds in some $D_i$ and $|\Sigma_i|\le5$, so $b_0\le n/2$ by Lemma~\ref{lem:small-images}.

\begin{proposition}\label{prop:binary-small}
    Suppose $Q_2$ is the only nonabelian Sylow subgroup of $Q$ and $s\in\{3,5\}$.
    Then~\eqref{eq:orbit} holds with $q=2$.
\end{proposition}

\begin{proof}
    Outside the three exceptions choose lines with trivial $D_i$-stabilizers and apply Lemma~\ref{lem:binary-cost} with $h=0$.
    By transitivity and~\eqref{eq:intertwiner}, the same exception holds at every index if it holds at one.
    In that case let $Y$ be the image of $Q$ in $V=\bigoplus_{i\in S}\widehat D_i$.
    The inverse image of the scalar subspace $M$ is $A$ by~\eqref{eq:central-embedding}.
    An element $x\in A$ lies in the kernel precisely when the selected weights all kill $x^2$, that is, when $x\in B$.
    Hence $\dim Y=n+u$ and $\dim(Y\cap M)=u$.

    In each $\widehat D_i$ choose a class $z_i$ of a noncentral involution, minimizing
    \begin{equation*}
        r=\dim(Y\cap L),\qquad L=\bigoplus_{i\in S}\langle z_i\rangle.
    \end{equation*}
    By Lemma~\ref{lem:fixed}, an involution representing $z_i$ has both eigenvalues $1$ and $-1$.
    Choose a nonzero vector $w_i$ that it fixes.
    This involution generates $(R_i)_{w_i}$ by~\eqref{eq:line-stabilizer} and Lemma~\ref{lem:regular-lines}.
    Thus $Q_w$ maps into $Y\cap L$ and the map is injective since $A_w=1$, giving $h\le r$.

    In each summand we can choose a basis of such classes.
    Taking the $j$th basis vector in every summand for $j=1,\ldots,k$ gives $k$ possible spaces $L$ in direct sum.
    Hence $kr\le n+u$.
    For $s=3$ we have $u=0$, and the bounds on $b_0$ give $b_0+2h\le n$ in both cases.

    For $s=5$ the scalar subspace $M$ is a sum of one line from each summand.
    In $V/Y$ their generators have rank $d-u$.
    Since the permitted classes span each summand, we can replace the generators one at a time by permitted classes without decreasing this rank.
    Thus $r\le u$.
    Adding this to $3r\le n+u$ gives $4h\le4r\le n+2u$, so $b_0+2h\le n+u$ since $b_0\le n/2$.
    Lemma~\ref{lem:binary-cost} completes the proof.
\end{proof}

\section{The kernel on the support}\label{sec:kernel}

Suppose that $Q\ne A$ and return to the $Q$-isotypic decomposition $W=\bigoplus_{i\in I}W_i$ of Section~\ref{sec:structure}.
We first choose a set $S\subseteq I$ by Proposition~\ref{prop:support} with $k=1$ and then a prime $q\mid |A|$ as in Lemma~\ref{lem:prime-choice}.
In particular, $q$ need not divide $|Q:A|$.
For this $q$ use the notation $T,Z,B,D,L,X,d,n$ of Section~\ref{sec:structure}, so $d=d_q$.
Write $H_i$ for the stabilizer of $i$, and let $H_{(S)}=\bigcap_{i\in S}H_i$.
For $i\in S$ define
\begin{equation*}
    Y_i=\theta_i(X\cap H_{(S)})\le\PGammaL(U_i).
\end{equation*}
By~\eqref{eq:intertwiner}, $Y_i$ normalizes $D_i$ and centralizes $D_{i,q}$, since $X$ acts trivially on $D$.
The next lemma allows us to choose a line in each $U_i$ independently of all the others.

\begin{lemma}\label{lem:kernel}
    Let $S\subseteq I$ detect $A$, and let $P$ be the permutation group induced on $S$ by its setwise stabilizer in $H$.
    Suppose that $q\mid |A|$ and $|P|_q<q^d$.
    If for every $i\in S$ there is an $E$-line in $U_i$ whose stabilizer in $Y_i$ is a $q'$-group, then~\eqref{eq:orbit} holds for $q$.
\end{lemma}

\begin{proof}
    Choose a nonzero vector $w_i$ on each of the given lines and set $w=\sum_{i\in S}w_i$.
    Since $S$ detects $A=Z(Q)$, the sum of the selected simple modules is faithful for $Q$: every nontrivial normal subgroup of the nilpotent group $Q$ meets its centre nontrivially.
    Also $A_w=1$.

    Put $N=H_w\cap H_{(S)}$, so $H_w/N$ embeds in $P$.
    Each $q$-element $x\in N$ fixes the lines spanned by the $\lambda_i|_B$ for $i\in S$.
    It fixes these lines pointwise since $\F_q^\times$ is a $q'$-group.
    The weights span $B^*$, so $x\in L$.

    If also $x\in X$, then $x$ fixes each $w_i$ and hence preserves the simple module $U_i$ generated by $w_i$.
    Now $\theta_i(x)\in Y_i$ stabilizes $Ew_i$, so $\theta_i(x)=1$.
    By~\eqref{eq:intertwiner}, $[Q,x]$ acts trivially on every selected $U_i$.
    Thus $x\in C_H(Q)=A$ and $x=1$.
    In particular, $T_w=1$ since $T\le X\cap H_{(S)}$.

    We have shown that a Sylow $q$-subgroup of $N$ embeds in $L/X$.
    By Lemma~\ref{lem:reduction} and the normality of $T$ in $H$,
    \begin{equation*}
        |H_w|_q\le |P|_q|L:X|_q<q^{d+n}\le |T|\le |H:H_w|_q.
        \qedhere
    \end{equation*}
\end{proof}

The estimate concerns $N\cap X$, not the whole of $H_w\cap X$.
In particular, we need not rule out nontrivial permutations of $S$.
When $D=0$ the same argument applies with $L=X$.

We next show that order bounds for completely reducible groups apply to the linear part of each local action.
We do not assume that the induced group itself is completely reducible.

\begin{lemma}\label{lem:local-cr}
    For each $i\in S$ and each prime $\ell$ with $D_{i,\ell}\ne1$, the image of $Y_i\cap\PGL(U_i)$ on $D_{i,\ell}$ is contained in a solvable completely reducible symplectic group.
\end{lemma}

\begin{proof}
    Put $L_\ell=C_H(B_\ell)$.
    The group $H_{(S)}$ preserves each of the selected weight lines in $B_\ell^*$.
    Since these lines span, its image on $B_\ell^*$ is diagonal in a suitable basis and has order prime to $\ell$.
    Let $J$ be the stabilizer of the vector $\alpha_i|_{B_\ell}$ in $L_\ell H_{(S)}$.
    Thus $L_\ell\unlhd J$ and $\ell\nmid |J:L_\ell|$.
    By Lemma~\ref{lem:reduction}, $Q_\ell/A_\ell$ is completely reducible for $L_\ell$, hence also for $J$ by averaging an $L_\ell$-equivariant projection over the cosets.
    Since $J$ preserves the commutator form defined by $\alpha_i|_{B_\ell}$, its image on the quotient $D_{i,\ell}$ by the radical is symplectic and completely reducible.
    By~\eqref{eq:intertwiner}, every element of $X\cap H_{(S)}$ with linear projective image at $i$ fixes $\alpha_i$ and so belongs to $J$.
\end{proof}

\section{Counting fixed lines}\label{sec:lines}

To apply Lemma~\ref{lem:kernel} we must find a line whose stabilizer has order prime to $q$.
We do this by bounding the proportion of lines fixed by subgroups of order $q$.
We need only one such line in each simple module, and the choice may depend on $q$.

Fix $i\in S$ and write $U=U_i$, $\Delta=D_i$ and $\Delta_\ell=D_{i,\ell}$.
As before, $E=\F_s$ and $m=\dim_E U$.
Let $q\mid s-1$ be prime, and suppose that $Y\le\PGammaL(U)$ normalizes $\Delta$ and centralizes $\Delta_q$.
Write $Y_0=Y\cap\PGL(U)$.
For each prime $\ell\mid m$ assume that the group induced by $Y_0$ on $\Delta_\ell$ is contained in a solvable completely reducible subgroup $K_\ell$ of $\Sp(\Delta_\ell)$.
These hypotheses hold for $Y_i$ by Lemma~\ref{lem:local-cr}.
It is only the \emph{linear} part of $Y$ that must satisfy this last condition.

\subsection{An order bound}

In the following bound put $a=m_q$, $b=m/a$ and $\kappa=24^{1/3}$.
By Lemma~\ref{lem:local} the kernel of the action of $Y_0$ on $\Delta$ is contained in $\Delta$, and $|\Delta_\ell|=m_\ell^2$.
Since $Y_0$ centralizes $\Delta_q$, Wolf's theorem~\cite[Theorem~3.1(a)]{wolf-1982} gives
\begin{equation}\label{eq:normalizer-bound}
    |Y_0|\le m^2\prod_{\ell\mid b}|K_\ell|
    \le m^2\prod_{\ell\mid b}\frac{|\Delta_\ell|^\alpha}{\kappa}
    \le \frac{a^2 b^{13/2}}{\kappa^{\omega(b)}},
\end{equation}
where $\alpha=\log_9(48\kappa)<9/4$ and $\omega(b)$ is the number of distinct prime divisors of $b$.
For $b=2,3$ we use $|K_b|\le|\Sp_2(b)|$ to replace $b^{13/2}/\kappa$ by $24,216$, respectively.

\subsection{Fixed lines of elements of prime order}

For the eigenvalue bound we use the action on the matrix algebra, as in Yang~\cite[version~1, Lemma~8.1]{yang-2026}.
Here we need the exact sum of the squared multiplicities as well as the number of projective lifts inducing a given action on $\Delta$.
We therefore count fixed dimensions rather than estimate traces.

\begin{lemma}\label{lem:line-count}
    For each $g\in Y_0$ of order $q$, put $c^2=|\Delta:C_\Delta(g)|$ and write $h_1,\ldots,h_q$ for the multiplicities of the possible eigenvalues of a lift of $g$ over $\overline E$, allowing zeros.
    Put $h=\max_j h_j$.
    The following bounds hold for the subgroups of order $q$ in $Y$.
    \begin{enumerate}
        \item\label{item:phase} For each such $g$, the number $c$ is an integer prime to $q$.
        If the lift fails to commute with a representative of some direction fixed by $g$, then $h=m/q$.
        Otherwise $c>1$ and
        \begin{equation}\label{eq:multiplicities}
            \sum_j h_j^2=\frac{m^2}{q}\left(1+\frac{q-1}{c^2}\right),
            \qquad h\le\frac{m}{q}\left(1+\frac{q-1}{c}\right).
        \end{equation}
        For a prescribed action on $\Delta$ there are at most $c^2$ elements of this second kind.
        If $q\nmid m$, only the second kind occurs.
        \item\label{item:linear-lines} The proportion of lines fixed by $g$ is at most $(m/h)s^{h-m}$.
        We have $h\le 2m/3$ if $q=2$ and $h\le m/2$ if $q$ is odd.
        In the latter case the proportion is at most $2/(s^{m/2}+1)$.
        \item\label{item:field-lines} If $Y$ has a subgroup of order $q$ outside $Y_0$, then $s=t^q$ with $q\mid t-1$.
        There are at most $|Y_0|$ such subgroups, each fixing a proportion less than
        \begin{equation*}
            \frac{t}{t-1}t^{-(q-1)(m-1)}
        \end{equation*}
        of the lines.
    \end{enumerate}
\end{lemma}

\begin{proof}
    For $\ell\ne q$ the action of $g$ on $\Delta_\ell$ is coprime and symplectic.
    Its fixed space and its commutator space are complementary and orthogonal, hence nondegenerate.
    Since $g$ fixes $\Delta_q$ pointwise, this proves the assertion about $c$ and shows that the pairing on $C_\Delta(g)$ is nondegenerate on each Sylow factor.

    Let $G$ be a lift of $g$.
    Since $G^q$ is scalar and $q\ne p$, the matrix $G$ is semisimple.
    For a fixed direction $\delta$ with representative $R_\delta$ we have $G^{-1}R_\delta G=\zeta R_\delta$, where $\zeta^q=\zeta^{|\delta|}=1$.
    If $\zeta\ne1$, then $G$ is conjugate to a primitive $q$th root of unity times $G$, so all multiplicities are equal.
    This cannot occur when $q\nmid m$.

    Suppose then that $G$ commutes with all such representatives.
    If $c=1$, it commutes with a basis of $\End_E(U)$ by Lemma~\ref{lem:local}, which is impossible.
    Conjugation by $G$ permutes the lines of this basis.
    Each orbit of length $q$ contributes one dimension to the fixed algebra since conjugation has order $q$.
    Writing $f=|C_\Delta(g)|=m^2/c^2$, we obtain
    \begin{equation*}
        \sum_jh_j^2=\dim_E C_{\End_E(U)}(G)=f+(m^2-f)/q.
    \end{equation*}
    Now $h^2+(m-h)^2/(q-1)\le\sum_jh_j^2$ gives~\eqref{eq:multiplicities}.
    Two such projective elements inducing the same action on $\Delta$ differ by a direction orthogonal to $C_\Delta(g)$.
    There are $c^2$ choices for this direction.

    If $q=2$ and $c>1$, then $c\ge3$.
    If $q$ is odd and $c\ge3$, then $(q-2)(c-2)\ge2$ since $q\nmid c$.
    These inequalities give the asserted bounds on $h$ except when $c=2$ and the fixed representatives commute with $G$.
    In that case they preserve each eigenspace of $G$ over $\overline E$.
    On any nonzero eigenspace their restrictions have distinct conjugation characters under $C_\Delta(g)$ by nondegeneracy.
    They are therefore linearly independent, so the dimension of the eigenspace is at least $\sqrt f=m/2$.
    There are at least two eigenspaces, and hence $h=m/2$.

    For any upper bound $h\le H_0\le m$, the proportion of fixed lines is at most
    \begin{equation*}
        \frac{\sum_j(s^{h_j}-1)}{s^m-1}
        \le\frac{m}{H_0}\frac{s^{H_0}-1}{s^m-1}
        \le\frac{m}{H_0}s^{H_0-m},
    \end{equation*}
    since $(s^x-1)/x$ increases for $x>0$.
    Taking $H_0=h$ or $m/2$ gives the required estimates.

    Finally each subgroup in~\textup{(\ref{item:field-lines})} contains exactly one element inducing the $t$th power map on $E$, since the field group is cyclic.
    This gives the bound on their number, and $t\equiv s\equiv1\pmod q$.
    By Lemma~\ref{lem:fixed} the proportion of fixed lines is $\ell_t(m)/\ell_s(m)$, which gives the stated bound.
\end{proof}

Sum the proportions of fixed lines over the subgroups of order $q$ in $Y$.
Write $\Sigma_0$ for the contribution from subgroups contained in $Y_0$ and $\Sigma_1$ for the rest.
A line with $q'$-stabilizer exists if $\Sigma_0+\Sigma_1<1$.
Since each subgroup has $q-1$ generators, Lemma~\ref{lem:line-count} gives
\begin{equation}\label{eq:line-sums}
    \Sigma_0\le
    \begin{cases}
        |Y_0|s^{-m/2} & \text{if $q$ is odd},\\
        (3/2)i_2(Y_0)s^{-m/3} & \text{if $q=2$},
    \end{cases}
    \qquad
    \Sigma_1\le\frac{t}{t-1}\frac{|Y_0|}{t^{(q-1)(m-1)}},
\end{equation}
where $i_2(Y_0)$ is the number of involutions in $Y_0$ and the second bound is needed only when $s=t^q$.

\subsection{When the dimension is a power of the chosen prime}

\begin{lemma}\label{lem:free-line}
    Suppose $m$ is a power of $q$ and $s\notin\{3,5,9\}$.
    Then some line in $U$ has a $q'$-stabilizer in $Y$.
\end{lemma}

\begin{proof}
    Here $\Delta=\Delta_q$ and we may enlarge $Y$ to the projective semilinear centralizer of $\Delta$.
    Then $Y_0=\Delta$ by Lemma~\ref{lem:local}, and $Y$ is abelian since $Y/\Delta$ is cyclic and $\Delta$ is central.
    If $\Sigma_1=0$, Lemma~\ref{lem:regular-lines} suffices.
    Otherwise $s=t^q$ with $q\mid t-1$, so $t\ge4$ and $t^{q-1}\ge5$.
    By Lemma~\ref{lem:fixed} each nonidentity direction fixes a proportion at most $q s^{-m(1-1/q)}$ of the lines.
    Thus for $m\ge3$, by~\eqref{eq:line-sums},
    \begin{equation*}
        \Sigma_0+\Sigma_1\le \frac{2m^2}{5^m}+\frac{4m^2}{3\cdot5^{m-1}}<1.
    \end{equation*}

    If $m=2$, then $q=2$ and the involutions outside $\Delta$ form a coset $\Delta\tau$.
    If $1\ne\delta\in\Delta$ fixes a line, $\tau$ permutes its two eigenlines and any direction outside $\langle\delta\rangle$ interchanges them by the commutator pairing.
    Hence some member of $\Delta\tau$ fixes both.
    The four involutions in this coset therefore account for all lines to be excluded, at most $4(t+1)<t^2+1$ since $t\ge5$.
\end{proof}

\section{Composite dimensions with an odd prime divisor}\label{sec:composite}

Keep the hypotheses of Section~\ref{sec:lines} and write $a=m_q$, $b=m/a$.
The same order bound will handle both mixed dimensions and odd prime powers.
For convenience put $f(z)=z^{13/2}/\kappa$ for real $z\ge2$, so~\eqref{eq:normalizer-bound} gives $|Y_0|\le a^2 f(b)$ when $b>1$.
For $b=9,27$ we have the sharper bounds
\begin{equation}\label{eq:ternary-orders}
    |K_3|\le
    \begin{cases}
        1152 &\text{if } b=9,\\
        82944 &\text{if } b=27
    \end{cases}
\end{equation}
by Yang~\cite[Lemma~2.17(8)--(9)]{yang-2010} applied to the completely reducible symplectic group $K_3$.
We use only the order bounds in these two parts of Yang's lemma.

\begin{proposition}\label{prop:composite}
    Suppose that $m$ is composite, has an odd prime divisor and is not a power of $q$.
    Then some line in $U$ has a $q'$-stabilizer in $Y$.
\end{proposition}

\begin{proof}
    We have $m\ge6$, $b>1$ and $s\ge7$ since at least two distinct primes divide $s-1$.
    We estimate the two sums in~\eqref{eq:line-sums}.

    \noindent\textbf{Case 1.} Suppose $q$ is odd.
    If $s=t^q$, then $t\ge4$, so $\Sigma_1\le(4/3)f(m)/16^{m-1}<0.06$ for $m\ge6$.
    For the linear part we claim that $\Sigma_0\le |Y_0|s^{-m/2}<0.7$.

    If $a\ge3$ and $b=2$, use $|Y_0|\le24a^2$ and $24a^2/7^a\le216/343$.
    For $a,b\ge3$ use $a^2 f(b)/7^{ab/2}$, which decreases in each variable and is less than $0.63$ at $a=b=3$.
    If $a=1$ and $m$ has two or more prime divisors, then $s\ge31$ since $q\nmid m$.
    Thus~\eqref{eq:normalizer-bound} gives $|Y_0|s^{-m/2}\le f(m)/(\kappa\,31^{m/2})<0.47$ for $m\ge6$.
    Finally, if $a=1$ and $m$ is an odd prime power, then $s\ge16$.
    For $m=9$ use $|Y_0|\le81\cdot1152$ by~\eqref{eq:ternary-orders}; otherwise $m\ge25$ and $f(m)/16^{m/2}<0.01$.
    This proves the claim.

    \noindent\textbf{Case 2.} Suppose $q=2$.
    Here $b$ is odd and $b\ge3$.
    If $s=t^2$, then $t\ge5$ since $t$ is odd and $t^2-1$ has an odd prime divisor.
    For $m\ge12$ we therefore have
    \begin{equation*}
        \Sigma_1\le(5/4)f(m)/5^{m-1}<0.1.
    \end{equation*}
    For $m=6,9,10$ the bounds on $|Y_0|$ are $4\cdot216$, $81\cdot1152$ and $4f(5)$, respectively.
    Thus $\Sigma_1<0.35$ in each case.

    We first count linear involutions for $b$ prime or $b=9$.
    In either case the odd part of $\Delta$ is a single symplectic space.
    If the induced action has negative eigenspace of size $c^2$ there, allowing $c=1$ for the identity, it has at most $a^2c^2$ involutory lifts.
    Indeed, two lifts differ by a direction inverted by the action, and the $2$-part of this direction has at most $a^2$ choices.
    If $b$ is prime, the induced action on $\Delta_b$ is $I$ or $-I$, so
    \begin{equation*}
        i_2(Y_0)\le a^2(1+b^2)-1.
    \end{equation*}

    For $b=9$ we need the number of noncentral involutions in $K_3$.
    Those in $\Sp_4(3)$ form a class of size $|\Sp_4(3)|/|\Sp_2(3)|^2=90$, since their eigenspaces are complementary orthogonal planes.
    Their images in $G=\operatorname{PSp}_4(3)$ form the class $2A$ of size $45$.
    The projective image of $K_3$ lies in a maximal subgroup $M$ of $G$ by solvability.
    In the order of the five classes of maximal subgroups in the \emph{Atlas}~\cite[pp.~26--27]{conwayAtlasFiniteGroups1985}, the indices are $27,36,40,40,45$ and the permutation character values at $x\in 2A$ are $3,12,8,16,13$.
    Hence $|x^G\cap M|=45(\Ind_M^G1_M)(x)/|G:M|\le18$.
    This gives at most $36$ noncentral involutions in $K_3$, so
    \begin{equation*}
        i_2(Y_0)\le a^2(1+36\cdot9+81)-1=406a^2-1.
    \end{equation*}

    \noindent\textbf{Case 2a.} Suppose $a\ge2$.
    For $b\ge5$ we have
    \begin{equation*}
        i_2(Y_0)\le a^2 7^{2b/3}/12.
    \end{equation*}
    For $b=5,7,9,11,13$ this follows from the two preceding counts, and for $b\ge15$ use $f(b)\le7^{2b/3}/12$, which holds at $15$ and persists by monotonicity.
    Thus $\Sigma_0\le(a^2/8)7^{-(a-2)b/3}\le1/2$.

    For $b=3$ and $a\ge4$, we have $\Sigma_0\le15a^2/7^a<0.11$.
    If $a=2$ and $b=3$, at most nine involutions commute on lifting with every fixed representative, by Lemma~\ref{lem:line-count} with $c=3$.
    For all others $h=3$, and there are at most $39$ involutions in total.
    Hence $\Sigma_0\le 9(3/2)/7^2+39\cdot2/7^3<0.51$.

    \noindent\textbf{Case 2b.} Suppose $a=1$.
    Then $m=b$ is odd and composite.
    For $m\ge35$ we have $\Sigma_0\le(3/2)f(m)/7^{m/3}<0.79$.
    If $m$ has at least two prime divisors, then $s\ge31$ and $m\ge15$, giving $(3/2)f(m)/31^{m/3}<0.81$ as an upper bound for $\Sigma_0$.
    Both bounds decrease from the indicated starting points.

    It remains to consider $m=25,27,9$.
    For $m=25$ we have $s\ge11$ and $c\ge5$ in~\eqref{eq:multiplicities}, so $h\le15$ and $\Sigma_0\le2f(25)/11^{10}<0.04$.
    For $m=27$ each involution induces a nontrivial involution on $\Delta_3$.
    For a fixed induced involution there are at most $c^2$ lifts and $m-h\ge(m/2)(1-1/c)$.
    Hence~\eqref{eq:ternary-orders} gives
    \begin{equation*}
        \Sigma_0\le82944\max_{c\in\{3,9,27\}}\frac{2c^2}{7^{(27/2)(1-1/c)}}<0.04.
    \end{equation*}

    Finally let $m=9$.
    If $s\ge13$, then $\Sigma_0\le(3/2)405/13^3<0.28$.
    Otherwise $s=7$ and $\Sigma_1=0$.
    The noncentral involutions on $\Delta_3$ have at most $324$ lifts in total and $-I$ has at most $81$.
    By~\eqref{eq:multiplicities} their respective eigenvalue multiplicities are $(6,3)$ and $(5,4)$.
    Consequently
    \begin{equation*}
        \Sigma_0\le\frac{324(7^6+7^3-2)+81(7^5+7^4-2)}{7^9-1}<1.
        \qedhere
    \end{equation*}
\end{proof}

\section{Odd prime dimensions}\label{sec:odd-prime}

We now take $m=\ell$ for an odd prime $\ell\ne q$ in the setting of Section~\ref{sec:lines}.
Here $\Delta$ is a symplectic plane over $\F_\ell$.
We give a direct construction in this case.
It also covers semilinear involutions over $\F_{25}$, for which counting all lifts of the induced transformations separately would give too large a bound.

\begin{lemma}\label{lem:odd-prime}
    Suppose $m=\ell$ is an odd prime different from $q$ and $(m,s,q)\ne(3,7,2)$.
    Then some line in $U$ has a $q'$-stabilizer in $Y$.
\end{lemma}

\begin{proof}
    Since $q\ell\mid s-1$, we have $s\ge2\ell+1$.
    If $s=2\ell+1$, then $q=2$, $\ell\ge5$ and $s$ is not a square.
    Each involution induces $-I$ on $\Delta$ since this is the only involution in $\Sp_2(\ell)$ and the kernel has odd order.
    By Lemma~\ref{lem:line-count} there are at most $\ell^2$ such involutions, with $h\le(\ell+1)/2$.
    Together they fix a proportion at most $2\ell^2/(2\ell+1)^{(\ell-1)/2}<1$ of the lines.

    Suppose $s>2\ell+1$.
    The $\ell$th power of a representative of a direction, modulo $(E^\times)^\ell$, defines a linear form $\varphi$ on $\Delta$ after identifying $E^\times/(E^\times)^\ell$ with $\F_\ell^+$.
    Indeed, the commutators are in $\mu_\ell$ and $\ell$ is odd.
    Suppose first that $\varphi\ne0$.
    The image of $Y_0$ in $\Sp_2(\ell)$ fixes $\varphi$, so $Y_0$ is an $\ell$-group.
    If there are subgroups of order $q$, then $s=t^q$ and each has a unique generator inducing the $t$th power map.
    Its action on $\Delta$ has determinant $t\bmod\ell$ by the commutator pairing and multiplies $\varphi$ by $t$.
    Hence it acts trivially on $\ker\varphi$ and there are at most $\ell$ possible actions.
    Two lifts with the same action and field part differ by a direction in the kernel of the norm $1+g+\cdots+g^{q-1}$, where $g$ is the induced action on $\Delta$.
    This kernel has dimension at most one since the norm is multiplication by $q$ on $\ker\varphi$.
    Thus Lemma~\ref{lem:line-count} bounds the proportion excluded by
    \begin{equation*}
        \frac{t}{t-1}\frac{\ell^2}{t^{(q-1)(\ell-1)}}<1,
    \end{equation*}
    since $t\ge2\ell-1$ if $q=2$, and $t^{q-1}\ge16$ otherwise.

    Now let $\varphi=0$.
    Lift a symplectic basis of $\Delta$ to matrices $Z,V$ of order $\ell$ with $VZ=\omega ZV$ for a primitive $\ell$th root $\omega$.
    Taking the $V$-orbit of a nonzero fixed vector of $Z$ gives a basis $(e_j)_{j\in\F_\ell}$ with $e_j^Z=\omega^j e_j$ and $e_j^V=e_{j+1}$.
    Let $u$ generate $E^\times$.
    Suppose that a subgroup of order $q$ stabilizes $E(e_0+ue_1)$.
    Choose a representative $x$ of a generator with field part the $d$th power map, where $d=1$ or $s=d^q$.
    Both $Z^x$ and $V^x$ have the form $\xi V^bZ^c$ with $\xi\in\mu_\ell$, since $(V^bZ^c)^\ell=I$.
    If $b\ne0$ for $Z^x$, this matrix cycles the coordinate lines with multipliers in $\mu_\ell$.
    Hence its fixed vector $e_0^x$ has all coordinates in $\mu_\ell$ after rescaling $x$, and so does $e_1^x=(e_0^x)^{V^x}$.
    Since $u^d\notin-\mu_\ell$, the image of $e_0+ue_1$ has no zero coordinate, a contradiction.

    Thus $x$ permutes the coordinate lines.
    This permutation is affine on $\F_\ell$ since it normalizes the cyclic group induced by $V$.
    The nonzero coefficients of the $e_j^x$ have pairwise ratios in $\mu_\ell$ by the formula for $V^x$.
    If $x$ interchanges indices $0,1$, then $q=2$ and $s-1\mid\ell(d+1)$.
    This is impossible for $d=1$ by $s>2\ell+1$, and for $s=d^2$ it would give $d-1\mid\ell$ with $d$ odd.
    Otherwise $x$ fixes both indices and hence all of them, with $s-1\mid\ell(d-1)$.
    For $s=d^q$ this gives $1+d+\cdots+d^{q-1}\mid\ell$, impossible since $q\mid d-1$.
    For $d=1$ the diagonal matrix $x$ has scalar $\ell$th power, again a contradiction.
\end{proof}

\section{Dimensions that are powers of two}\label{sec:two-power}

Suppose that $m=2^a$ with $a\ge1$ and $q$ is odd.
We use the bounds of Yang~\cite[Lemma~2.17(1)--(4)]{yang-2010} for solvable completely reducible subgroups $K$ of $\Sp_{2a}(2)$.
Write $c_q(K)$ for the number of subgroups of order $q$, so the number of elements of order $q$ is $(q-1)c_q(K)$.
The upper bounds we need are
\begin{equation}\label{eq:yang-counts}
    \begin{array}{c|rrrr}
        a&1&2&3&4\\ \hline
        c_3(K)&1&4&121&941\\
        c_q(K)\ (q\ge5)&0&1&1&941
    \end{array}
\end{equation}
Indeed, for $a=2,3$ there are at most four and six elements of prime order greater than three, respectively.
For $a=4$ the total number of elements of prime order is at most $1883$.
Here we take $K=K_2$ from Section~\ref{sec:lines}.

\begin{proposition}\label{prop:two-power}
    In the setting of Lemma~\ref{lem:line-count}, suppose that $m=2^a$ with $a\ge1$, that $s\notin\{3,5,9\}$ and that $q$ is odd.
    If $(m,s,q)\ne(2,7,3)$, then some line in $U$ has a $q'$-stabilizer in $Y$.
\end{proposition}

\begin{proof}
    If $s=t^q$, then $t$ is odd and $q\mid t-1$, so $t\ge7$.
    For $m=2$ we have $|Y_0|\le24$, so~\eqref{eq:line-sums} gives $\Sigma_0+\Sigma_1\le24(1/343+7/(6\cdot49))<1$.
    For $m\ge4$, since $(1-1/q)(m-1)\ge m/2$, equations~\eqref{eq:normalizer-bound} and~\eqref{eq:line-sums} give
    \begin{equation*}
        \Sigma_0+\Sigma_1\le(13/6)m^{13/2}343^{-m/2}<1.
    \end{equation*}

    We may therefore assume $\Sigma_1=0$.
    Since $s\ge7$, for $m\ge32$ we have $\Sigma_0\le m^{13/2}7^{-m/2}<1$.
    For smaller $m$ each subgroup of order $q$ in $Y_0$ maps injectively into $K$ since the projective centralizer of $\Delta$ is a $2$-group.
    If $g$ generates the image and $g-1$ has rank $2b$ on $\Delta$, there are at most $2^{2b}$ lifts of this subgroup by Lemma~\ref{lem:line-count}, since we can prescribe the generator $g$.
    In particular,
    \begin{equation*}
        \Sigma_0\le\frac{2m^2 c_q(K)}{s^{m/2}+1}.
    \end{equation*}
    By~\eqref{eq:yang-counts} this is less than one for $m=2$ (where $s>7$ if $q=3$), for $m=16$, and for $m=4,8$ if $q\ge5$ or $s\ge13$.

    It remains to take $s=7$ and $q=3$.
    Suppose first that $m=8$.
    For $b=1,2,3$, respectively, the multiplicities in~\eqref{eq:multiplicities} have sum eight and sum of squares $32,24,22$.
    Thus, up to order, they are $(4,4,0),(4,2,2),(3,3,2)$.
    Counting all lifts of each subgroup in the image gives at most $2^{2b}\sum_{j=1}^3\ell_7(h_j)$ fixed lines, where $\ell_7(0)=0$.
    These bounds are $3200,6656,7808$, respectively.
    Since $121\cdot7808<\ell_7(8)=960800$, this proves the assertion for $m=8$.

    Finally let $m=4$.
    For $b=1,2$ the same calculation gives multiplicities $(2,2,0)$ and $(2,1,1)$, hence at most $16$ and $10$ fixed lines per lift, respectively.
    If no image has $b=2$, we exclude at most $4\cdot4\cdot16<400$ lines.
    Otherwise we must account for overlaps among the fixed sets.

    The square class of the square of a representative defines a $Y$-invariant quadratic form on $\Delta$ with polar form the commutator pairing, since $-1$ is a nonsquare in $\F_7$.
    Let $g$ have $b=2$.
    For a nonsingular $v$ the three vectors $v,v^g,v^{g^2}$ form the nonzero part of an anisotropic plane, since $1+g+g^2=0$.
    Its orthogonal complement is also anisotropic, as $g$ cycles its three nonzero vectors.
    These two planes account for all nonsingular vectors and are permuted by $Y$, since a sum of nonzero vectors from different planes is singular.

    Let $\pi$ be the action of $Y$ on $\Delta$.
    The image lies in $\GL_2(2)\wr S_2$, whose unique Sylow $3$-subgroup $D\cong C_3^2$ is the product of the two subgroups of order three on the planes.
    Its two coordinate subgroups have $b=1$ and its other two subgroups of order three have $b=2$.
    The former account for at most $2\cdot4\cdot16$ lines.
    All Sylow $3$-subgroups of $Y$ lie in the inverse image of $D$ under $\pi$, so there are at most $|\ker\pi|\le16$ of them.
    Each embeds in $D$ and lifts isomorphically to $\operatorname{SL}_4(7)$, since both $|Z(\operatorname{SL}_4(7))|$ and $|\PGL_4(7):\operatorname{PSL}_4(7)|$ are two.
    The lift is simultaneously diagonalizable over $\F_7$.
    Thus the two subgroups of the latter type in a given Sylow subgroup, if both present, have at least four common fixed lines.
    Hence each Sylow subgroup contributes at most $10+10-4$ lines of the latter type, and altogether we exclude at most
    \begin{equation*}
        2\cdot4\cdot16+16(10+10-4)=384<400=\ell_7(4).
        \qedhere
    \end{equation*}
\end{proof}

\section{The field of seven elements and the orbit theorem}\label{sec:orbit}

The local estimates leave two cases over $\F_7$.
In both we first choose lines on a basis of central weights, so that the remaining stabilizer modulo scalars acts faithfully on a sum of symplectic planes.

\begin{proposition}\label{prop:seven}
    In the setting of Section~\ref{sec:kernel}, suppose that $s=7$ and $m\in\{2,3\}$.
    Then~\eqref{eq:orbit} holds for some prime dividing $|A|$.
\end{proposition}

\begin{proof}
    Since the weights of $A$ take values in $\F_7^\times$, the exponent of $A$ divides six and $y=d_3$.
    For any $S\subseteq I$ detecting $A$ we have $H_{(S)}\le C$, since the field is prime.
    The only nonabelian Sylow subgroup of $Q$ is $Q_m$, by Lemma~\ref{lem:local}.
    By~\eqref{eq:linear-order} and~\eqref{eq:central-embedding} at $m$, the group $K=C/Q$ acts faithfully and completely reducibly on $V=Q_m/A_m$, and
    \begin{equation*}
        V\hookrightarrow\bigoplus_{i\in J}D_i,\qquad
        K\hookrightarrow\prod_{i\in J}\Sp_2(m)
    \end{equation*}
    whenever the weights indexed by $J\subseteq S$ restrict to a basis of $B_m^*$.

    At each $i\in J$ choose a line with trivial $D_i$-stabilizer by Lemma~\ref{lem:regular-lines}.
    Let $R$ be the subgroup of $H_{(S)}$ preserving these lines under the corresponding $\theta_i$.
    Each element of $R\cap Q$ has trivial image in every $D_i$ for $i\in J$ and hence belongs to $A$ by the first embedding.
    Thus $R/A$ embeds in $K$.
    Complete the choice of lines on $S$ and sum nonzero vectors on them to obtain $w$.
    Since $A_w=1$, the kernel $N=H_w\cap H_{(S)}$ embeds in $R/A$, and $Q_w=1$.

    \noindent\textbf{Case 1.} Let $m=2$ and take $S$ from Proposition~\ref{prop:support} with $k=1$, so $|S|=\max\{d_2,d_3\}$.
    Write $n=\dim_{\F_2}V\le 2d_2$.
    Each simple summand of $V$ embeds in some $D_i$, on which $K$ induces a subgroup of $\Sp_2(2)\cong S_3$.
    Hence $|N|_r\le|K|_r\le r^{n/2}$ for $r=2,3$ by Lemma~\ref{lem:small-images}.
    If $|S|\le d_2+n/2$, then
    \begin{equation*}
        |H_w|_2\le 2^{n/2}(|S|!)_2<2^{n+d_2}=|Q_2|\le |H:H_w|_2.
    \end{equation*}
    Otherwise $|S|=d_3>d_2+n/2\ge n$, so
    \begin{equation*}
        |H_w|_3\le3^{n/2}(d_3!)_3<3^{d_3}=|A_3|\le |H:H_w|_3.
    \end{equation*}

    \noindent\textbf{Case 2.} Let $m=3$.
    If $d_2<2d_3$, take $S$ from Proposition~\ref{prop:support} with $k=1$ and $q=3$ in Lemma~\ref{lem:prime-choice}, and apply Lemmas~\ref{lem:free-line} and~\ref{lem:kernel}.
    Otherwise Proposition~\ref{prop:support} with $k=2$ gives $|S|=d_2$ and two disjoint sets $J,J'$ indexing bases of $B_3^*$.
    Choose the lines on $J$ and form $R$ as above.

    Since $-I$ is the only involution of $\Sp_2(3)$, the involutions of $R/A$ are central.
    For $j\in J'$ the map $\theta_j$ factors through $R/A$ on $R$, so the images of these involutions commute.
    There is at most one distinct nonidentity image: two distinct involutions would both induce $-I$ on $D_j$, so their product would have order three in $C_{\PGL(U_j)}(D_j)=D_j$.
    Choose a line at $j$ moved by this nontrivial image if it exists, and choose all remaining lines arbitrarily.
    Any involution of $R/A$ preserving the chosen lines would act trivially on every $D_j$ for $j\in J'$, contrary to the embedding of $K$ above with $J'$ in place of $J$.
    Thus $N$ has odd order and
    \begin{equation*}
        |H_w|_2\le(d_2!)_2<2^{d_2}=|A_2|\le|H:H_w|_2.
        \qedhere
    \end{equation*}
\end{proof}

\begin{proof}[Proof of Theorem~\ref{thm:orbit}]
    Choose $A$ maximal among the abelian normal subgroups of $H$ and put $Q=C_{F(H)}(A)$.
    If $Q=A$, use Proposition~\ref{prop:torus}.
    Suppose that $Q\ne A$ and take $s,m$ as in Section~\ref{sec:structure}.
    If $s\in\{3,5,9\}$, then $A$ is a $2$-group since it embeds in a product of copies of $\F_s^\times$.
    As $A=Z(Q)$ and $Q$ is nilpotent, $Q$ is also a $2$-group.
    Apply Proposition~\ref{prop:binary-small} for $s=3,5$ and Proposition~\ref{prop:torus} for $s=9$.
    For $s=7$ and $m\in\{2,3\}$ use Proposition~\ref{prop:seven}.

    In every remaining case choose $S\subseteq I$ by Proposition~\ref{prop:support} with $k=1$ and $q\mid |A|$ by Lemma~\ref{lem:prime-choice}.
    Then $q\ne p$ and $q\mid s-1$.
    For each $i\in S$, Lemma~\ref{lem:local-cr} verifies the hypotheses of Section~\ref{sec:lines} for $Y_i$.
    If $m$ is a power of $q$, Lemma~\ref{lem:free-line} gives a line with $q'$-stabilizer in $Y_i$.
    Otherwise we obtain such a line from Proposition~\ref{prop:composite} if $m$ is composite with an odd prime divisor, Lemma~\ref{lem:odd-prime} if $m$ is an odd prime, and Proposition~\ref{prop:two-power} if $m$ is a power of two.
    Lemma~\ref{lem:kernel} now gives~\eqref{eq:orbit}.
\end{proof}

\section{Generalized Fitting height}\label{sec:generalized}

For a nonabelian minimal normal subgroup we use Qian's construction to obtain a degree that is also absent from the quotient.

\begin{proposition}\label{prop:nonabelian}
    Let $X$ have a unique minimal normal subgroup $M$, and suppose that $M$ is nonabelian.
    Then there is a faithful $\chi\in\IrrN(X)$ such that $\chi(1)\nmid |X:M|$.
    In particular, $\chi(1)$ is not an irreducible character degree of $X/M$.
\end{proposition}

\begin{proof}
    By Burnside's $p^a q^b$ theorem, some prime $r\ge5$ divides $|M|$.
    We have $C_X(M)=1$ by uniqueness, and the exceptions in Gagola's lemma~\cite[Lemma~1.2]{gagola-2005} occur only at $2$ and $3$.
    Thus the nonabelian case of Qian's argument~\cite[Lemmas~2.4 and~2.6 and the proof of Theorem~1.1, p.~410]{qian-2012} gives $\mu\in\Irr(M)$ with $\mu(1)_r^2>|X|_r$.
    As in that argument, every irreducible constituent $\chi$ of $\Ind_M^X\mu$ is faithful and belongs to $\IrrN(X)$.
    Moreover, Clifford's theorem and $\mu(1)\mid |M|$ give
    \begin{equation*}
        \chi(1)_r\ge\mu(1)_r\ge\frac{\mu(1)_r^2}{|M|_r}>|X:M|_r.
    \end{equation*}
    Thus $\chi(1)$ cannot be a degree of $X/M$.
\end{proof}

\begin{proof}[Proof of Theorem~\ref{thm:generalized}]
    We argue by induction on $t=h^*(G)$, the assertion being immediate for $t\le1$.
    Choose $X$ as in Lemma~\ref{lem:least} and let $M$ be its unique minimal normal subgroup.
    The hypothesis on abelian chief factors passes to quotients, and $\cdN(X)\subseteq\cdN(G)$ by inflation.
    Thus it suffices to prove the bound for $X$.

    If $M$ is abelian, then $X/C_X(M)$ is solvable.
    Lemma~\ref{lem:least} makes $X$ solvable, so Theorem~\ref{thm:height} applies.
    Otherwise the simple direct factors of $M$ are components of $X$, whence $M\le F^*(X)$.
    Proposition~\ref{prop:nonabelian} gives a degree in $\cdN(X)$ absent from $\cdN(X/M)$ and hence from $\cdN(X/F^*(X))$.
    Since $h^*(X/F^*(X))=t-1$, induction gives
    \begin{equation*}
        t\le 2+|\cdN(X/F^*(X))|\le 1+|\cdN(X)|.
        \qedhere
    \end{equation*}
\end{proof}

\end{document}